\documentclass{amsart}

\usepackage{amssymb}

\newtheorem{theorem}{Theorem}[section]
\newtheorem{definition}[theorem]{Definition}
\newtheorem{proposition}[theorem]{Proposition}
\newtheorem{corollary}[theorem]{Corollary}

\newtheorem{claim}[theorem]{Claim}

\newtheorem{lemma}[theorem]{Lemma}

\newtheorem{remark}[theorem]{Remark}

\renewcommand{\int}{\mathop{\mathrm{int}}}
\newcommand{\T}{\mathcal{T}}
\newcommand{\N}{\mathbb{N}}
\newcommand{\M}{\mathcal{M}}
\renewcommand{\S}{\mathcal{S}}
\newcommand{\bS}{\mathbb{S}}

\newcommand{\K}{\mathcal{K}}
\newcommand{\R}{\mathcal{R}}
\renewcommand{\O}{\mathcal{O}}

\newcommand{\C}{\mathcal{C}}

\newcommand{\sqset}{\sqsubseteq}

\newcommand{\X}{\mathcal{X}}

\newcommand{\Em}{\mathop{\texttt{Em}}}
\newcommand{\restrict}{\upharpoonright}
\newcommand{\AR}{\mathcal{AR}}
\newcommand{\depth}{\mathop{\mathrm{depth}}}
\renewcommand{\P}{\mathcal{P}}
\renewcommand{\skew}{\mathop{\mathrm{skew}}}
\newcommand{\Sk}{\mathbb{SK}}

\newcommand{\type}{\mathop{\mathrm{type}}}
\newcommand{\WS}{\mathbb{WS}}

\newcommand{\level}{\mathrm{\mathop{level}}}

\newcommand{\spencer}[1]{[[\ensuremath{\bigstar}Spencer:#1 \ensuremath{\bigstar}]]}

\title{Ramsey theory for trees without amalgamation}
\author{Stevo Todor\v{c}evi\'c and Spencer Unger}

\begin{document}

\maketitle

We prove some theorems about the infinite dimensional Ramsey theory of trees.
These include elementary proofs of some countable Ramsey theorems and
characterization of natural notions of Ramsey in terms of the associated notion
of Baire measurability.   Our theorems can be seen as a continuation of a
theorem of Ellentuck \cite{E}: In the space of infinite subsets of natural
numbers, a subset $X$ is Ramsey if and only if it is Baire measurable in the
Ellentuck topology.  There are several other similar results proved before which
can be seen as consequences of Ellentuck's theorem, see \cite{NW,GP,S}.  Closely
related results with a set theoretic perspective are due to Mathias \cite{M}.

Work on generalizations of Ellentuck's theorem was crystalized in an
axiomatization due to the first author \cite{TIRS} of a natural class of spaces
which satisfy an analog of Ellentuck's theorem.  These are called topological
Ramsey spaces.  In \cite{TIRS}, the first
author shows that many natural spaces that were considered previously satisfy
this axiomatization.  A precursor of this axiomatization is due to
Carlson-Simpson \cite{CS}.  We note that the spaces referenced so far have an
associated ``Ellentuck topology", but the axiomatization of \cite{TIRS} goes
beyond this setting and allows for a notion of ``abstract Baire" which need not
have an underlying topology.

In recent years, there has been significant interest in spaces for which the
axiomatization in \cite{TIRS} fails or at least appears to.  Notable examples
are spaces of copies of the rationals and the Rado graph, which were considered
in \cite{D-ISDAP,D-RGP}.  In Theorem \ref{thm1}, we give an elementary proof that there is a topological Ramsey space consisting of copies of
the rationals. In Section \ref{sec:other}, we indicate how use these techniques
to give a proof of the pigeonhole for a space of copies of the Rado graph.  The
issue of ``amalgamation properties" in such a space is addressed in \cite{DZ}
and related work in \cite{GT}.  Notably, the proofs of the pigeonhole principles
in \cite{D-RGP,D-ISDAP,DZ} use an argument of Harrington, which involves the
Erd\"os-Rado Theorem and complicated analysis of the forcing relation on an
uncountable poset.

In Section \ref{sec:dc}, we generalize some theorems of the first
author from \cite{TIRS}.  In particular, we give a characterization of Ramsey
sets consisting of a fixed embedding type defined relative to strong trees.
This theorem gives a topological characterization underlying the first author's
proof of Devlin's theorem that the rationals have finite big Ramsey degrees.
Also in this section, we show that a weaker notion of Ramsey defined from
natural finite approximations satisfies a similar characterization.

\section{Colorings of copies of the rationals}\label{sec:main1}

We work with the collection of finite binary sequences $2^{<\mathbb{N}}$ and a
version of the lexicographic ordering.  Let $s <^* t$ if
\begin{enumerate}
\item $s$ is incompatible with $t$ and if $n$ is least such that $s(n)\neq
t(n)$, then $s(n)<t(n)$, or
\item $s \frown 1 \sqset t$ or $t \frown 0 \sqset s$.
\end{enumerate}

We start with some basic propositions.  It is well-known that if $A \subseteq
2^{<\mathbb{N}}$ contains a copy of the rationals (with the induced suborder
from $<^*$) then the set $T_A = \{s \in 2^{<\N} \mid $ there are infinitely
many $a \in A$ with $s \sqset a\}$ is a perfect tree.  Moreover $T_A$ is the
maximal perfect tree contained in the set $\{ s \in 2^{<\N} \mid s \sqset a \in
A\}$.  See \cite{KT} Theorem 2.4(b) for a proof.

\begin{proposition} \label{setup} If $B \subseteq 2^{<\mathbb{N}}$ is a copy of
the rationals, then there is a copy of the rationals $A \subseteq B$ with the
following properties:

\begin{enumerate}
\item Elements of $A$ are pairwise incompatible.
\item If $S$ is the set of splitting nodes of $T_A$, then for all $s \in S$,
there is a unique $a \in A$ such that $s \frown 0 \sqset a$ and if $t \in S$ and
$b \in A$ with $\vert s \vert < \vert t \vert,\vert b \vert$, then $\vert a
\vert \leq \vert t \vert, \vert b \vert$.
\item Every element of $A$ is witnesses Part (2) for a unique $s \in S$.
\item The lengths of elements of $A,S$ are all distinct.
\end{enumerate}
\end{proposition}

\begin{proof} There are many ways to construct copies of the rationals which
consist of pairwise incompatible elements, see \cite{KT} Lemma 2.3 for one such
method.  So we assume that $B$ consists of pairwise incompatible elements.  We
construct $A = \{a_t \mid t \in 2^{<\N}\}$ and splitting nodes $s_t \in T_B$ for
$t \in 2^{<\N}$ with the property that $t \sqset t'$ implies $s_t \sqset
s_{t'}$ by induction.  The construction will ensure that $\{s_t \mid t \in
2^{<\N}\}$ is the set of splitting nodes of $T_A$ and for all $t$, $a_t$
witnesses Part (2) for $s_t$.

Fix an enumeration of $2^{<\N}$ with the property that initial segments appear
earlier in the enumeration. Let $s_\emptyset$ be the least splitting node of
$T_B$ and let $a_\emptyset \in B$ extend $s_\emptyset \frown 0$.  Let $t \in
2^{<\N}$ be least in our enumeration such that $a_t$ and $s_t$ have not been
defined.  Since $T_B$ is a perfect tree, we can choose a splitting node $s_t \in
T_B$ extending $s_{t \upharpoonright \vert t \vert -1} \frown t(\vert t \vert
-1)$ whose length is longer than all nodes appearing in the construction so far.
Then we choose $a_t \in B$ extending $s_t \frown 0$.  This completes the
construction.  It is straightforward to check that this works. \end{proof}

We now isolate a set of copies of rationals which satisfy some infinite
dimensional Ramsey theory.  We do this by placing restrictions on $T_A$

We define $\bS$ to be the set of perfect trees $S \subseteq 2^{<\N}$ with at
most one splitting node of each length.  For $S \in \bS$ let $\skew(S)$ be the
set of splitting nodes of $S$.  Let $\Sk$ be the set of $\skew(S)$ for $S \in
\bS$.  We use letters $X,Y,Z$ for elements of $\Sk$.

For $X \in \Sk$, let $\type(X)$ be the equivalence class under isomorphism
of the structure $(X,<_l,<^*)$ where $s <_l t$ if $\vert s \vert < \vert t
\vert$.  The following is immediate from the definition of $\type$.

\begin{proposition}\label{skew-iso}  Let $X,Y \in \Sk$.  There is $X'
\in \Sk$ with $X' \subseteq X$ and $\type(X') = \type(Y)$.  Moreover if the
types of $X$ and $Y$ agree on the $n$ $<_l$-least elements, then we can assume
that $T_X$ and $T_{X'}$ are equal restricted to their first $n$ levels.
\end{proposition}

Momentarily dropping our naming convention for elements of $\Sk$, if $S$ is
Devlin's $\wedge$-closed tree as constructed on page 144 of \cite{TIRS}, then
$\type(S)$ is determined by the following conditions where we take $S(k)$ to be
the set of $s \in S$ with $k$ elements of $S$ below them:

\begin{enumerate}
\item if $s,t \in
S(n)$ then $s <^* t$ if and only if $s <_l t$ and 
\item if $s \in S(m)$ and $t \in
S(n)$ for $m<n$ then $s<_l t$.
\end{enumerate}

We are now ready to state our main theorems for the section.  As discussed in
the introduction, a ``topological Ramsey space" is a space satisfying an analog
of Ellentuck's theorem.  The theorem relies on the existence of well-behaved
finite approximations and so these form a part of the theorem statement.  We
avoid giving the full abstract axiomatization from \cite{TIRS} here.  Instead, we
give the statements of the axioms in the special case we need for the proof of
Theorem \ref{thm3} and explain the content of the ``Abstract Ramsey theorem" of
\cite{TIRS} in this special case.

\begin{theorem} \label{thm1} Let $X^* \in \Sk$. Let $\mathcal{R}$ be the set of
$A \subseteq 2^{<\N}$ which satisfy the conclusion of Proposition \ref{setup}
and satisfy $\type(\skew(T_A)) = \type(X^*)$.  For $n \in \N$ and $A \in
\mathcal{R}$, let $e_n(A) = \{ s \upharpoonright k \mid s \in A$ and $k \leq
\vert a_n \vert$ where $a_n\in A \cup \skew(T_A)$ is $n^{th}$ least element in
$<_l \}$.  Then $(\mathcal{R},\subseteq, e_n)$ forms a Topological Ramsey space.
\end{theorem}

The trees $e_n(A)$ have terminal nodes and so are somewhat awkward to deal with,
so we replace them with an equivalent family of approximations.  For $A \in
\mathcal{R}$ as in the previous theorem, let $P_A = \{ t \in T_A \mid $ there
are $s \in A$ and $n$ such that $s \upharpoonright n = t$ and $s \upharpoonright
n+1 \notin T_A \}$.  Let $d_n$ be defined in a similar fashion to $e_n$, but
with $P_A \cup \skew(T_A)$ in place of $A \cup \skew(T_A)$.

The following proposition is straightforward from our restrictions on $A$.

\begin{proposition} For $A \in \mathcal{R}$, $e_n(A)$ is uniquely determined
from $d_n(A)$. \end{proposition}

It follows that the notions of Baire measurability and Ramsey defined on
$\mathcal{R}$ relative to $e_n$ and $d_n$ are the same.  The notions of Baire
measurability and Ramsey relative to some sequence of finite approximations like
$e_n$ or $d_n$ are defined below.  Hence it is equivalent to show the following:

\begin{theorem} \label{thm2} Let $\mathcal{R}$ be as in Theorem \ref{thm1}.
$(\mathcal{R},\subseteq, d_n)$ forms a topological Ramsey space. \end{theorem}

The advantage of this perspective is that we can view elements of $\mathcal{R}$
as pairs $(T,P)$ where $T$ is a perfect tree with $\type(\skew(T))$ fixed and $P
\subseteq T$ is a dense set of nodes which are ``close" to the splitting nodes
of $T$ analogous to the way $A$ is close to the splitting nodes of $T_A$ in
Proposition \ref{setup}.

The following theorem has all of the essential features of the previous theorem,
so we prove it instead and indicate the differences afterward.

\begin{theorem} \label{thm3} Let $X^* \in \Sk$.  Let $\mathcal{T}$ be the set of
perfect trees with $\type(\skew(T)) = \type(X^*)$ and let $d_n(T)$ be the set
$\{ t \upharpoonright k \mid t \in T$ and $k \leq \vert t_n \vert$ where $t_n$ is the
$n^{th}$ element of $\skew(T)$ according to $<_l\}$.  $(\mathcal{T},
\subseteq,d_n)$ forms a topological Ramsey space. \end{theorem}

By work in \cite{TIRS}, it is enough to show that $(\mathcal{T}, \subseteq,d_n)$
satisfies the axioms $A.1$ through $A.4$.  These appear below as Claims
\ref{A.1}, \ref{A.2}, \ref{A.3} and \ref{A.4} in the special case of Theorem
\ref{thm3}.  We define some of the essential
features of the appropriate Ellentuck topology and write out full statements of
the axioms in our special case.

The following claim is straightforward.

\begin{claim}[A.1]\label{A.1} We have
\begin{enumerate}
\item For all $S,T \in \mathcal{T}$, if $S \neq T$, then there is $n$ such that
$d_n(T) \neq d_n(S)$.
\item For all $S,T \in \mathcal{T}$, if $d_n(S) = d_m(T)$, then $m=n$ and
$d_k(S)=d_k(T)$ for all $k \leq m$.
\end{enumerate}
\end{claim}

The claim implies that there is a bijection between $\mathcal{T}$ and the set of
sequences of the form $\langle d_n(T) \mid n \in \mathbb{N}\rangle$.  It is
easy to see that this set of sequences is a closed subset of a space of the form
$X^{\mathbb{N}}$ where $X$ is countable and discrete.  Hence $\T$ has a natural
 zero dimensional, Polish topology with basic clopen sets $\{ T \in \T \mid d =
d_n(T) \}$ where $d = d_n(S)$ for some $S \in \T$.

The following claim shows that $\subset$ on $\mathcal{T}$ ``descends" to our
finite approximations $d_n$.  We define $d_m(S) \subseteq_{fin} d_n(T)$ if
$d_m(S) \subseteq d_n(T)$ and the top levels of $d_m(S)$ and $d_n(T)$ come from
the same level of $2^{<\mathbb{N}}$.

\begin{claim}[A.2]\label{A.2}  We have
\begin{enumerate}
\item For all $S,T \in \T$, $S \subseteq T$ if and only if for all $n$ there is
$m$ such that $d_n(S) \subseteq_{fin} d_m(T)$.
\item For all $\bar{m} \leq m$, if $d_{m}(T) \subseteq_{fin} d_n(U)$,
then there is $\bar{n} \leq n$ such that $d_{\bar{m}}(T) \subseteq_{fin}
d_{\bar{n}}(U)$.
\end{enumerate}
\end{claim}

The proof of the claim is straightforward.

Using the previous claim we can define a well behaved Ellentuck topology.
For $d = d_n(S)$ for some $S$, we define $[d,T] = \{ T' \in \T \mid d_n(T')=d$
and $T' \subseteq T\}$.  The Ellentuck topology is the topology generated by
sets of the form $[d,T]$.  Clearly every metrically open set (defined above) is
Ellentuck open and every $[d,T]$ is closed in the metric topology.

We are now in a position to explain the content of the ``Abstract Ramsey
Theorem" from \cite{TIRS} in our special case.  For this we need a few
definitions.

\begin{definition} \label{def:Ramsey} We say that a set $\X \subseteq \T$ is
Ramsey if for any nonempty set of the form $[d,T]$ there is $T' \in
[\depth_T(d),T]$ such that $[d,T'] \subseteq \X$ or $[d,T'] \subseteq \T - \X$.
A set $\X$ which is Ramsey is Ramsey null if for any $[d,T]$ the witnessing $T'$
satisfies $[d,T'] \subseteq \T-\X$. \end{definition}

In this setting, ``$(\T,\subseteq,d_n)$ is a topological Ramsey space" is the
assertion that every Baire measurable set in the Ellentuck topology is Ramsey
and every Ellentuck meager set is Ramsey null.  Theorem 4.27 of \cite{TIRS} translates to the statement that
\begin{enumerate}
\item Claims \ref{A.1}, \ref{A.2}, \ref{A.3} and \ref{A.4}, and
\item the set of all sequences $\langle d_n(T) \mid n \in \mathbb{N}\rangle$ is
a closed subset of a space of the form $X^{\mathbb{N}}$ where $X$ is countable
and discrete
\end{enumerate}
imply that $(\T,\subseteq,d_n)$ is a topological Ramsey space.

To set up the next claim, for $d = d_n(S)$ for some $S$, we let $\depth_T(d)$ be
the least $k$ such that there is $T$ with $d \subseteq_{fin} d_k(T)$ if it
exists and $\infty$ otherwise.  Also, for an natural number $k$, we abbreviate
$[d_k(T),T]$ by $[k,T]$.

\begin{claim}[A.3] \label{A.3}  Let $d = d_n(U)$ for some $U \in \T$.
\begin{enumerate}
\item[A.3(1)] If $\depth_T(d) < \infty$ then $[d,S] \neq \emptyset$ for all $S
\in [\depth_T(d),T]$.
\item[A.3(2)] If $S \subseteq T$ and $[d,S] \neq \emptyset$, then there is $S'
\in [\depth_T(d),T]$ such that $[d,S'] \subseteq [d,S]$.
\end{enumerate}
 \end{claim}

We note that in Part (2), Part (1) implies that $[d,S'] \neq \emptyset$.

\begin{proof} We start with Part (1).  Suppose that $\depth_T(d)<\infty$ and $S
\in [\depth_T(d),T]$  Let $X$ be the set of splitting nodes of $S$ that are
$\sqset$ comparable with some element of $d$.  Clearly $X \in \Sk$.  By
Proposition \ref{skew-iso} with $Y=X^*$ from the definition of $\T$ and $X$, there is $X' \subseteq X$ in $\Sk$ with $\type(X') = \type(X^*)$
(hence $T_{X'} \in \T$).  By the ``moreover" part of the proposition, we have $d
\sqset T_{X'}$ by which we mean that $d \subseteq T_{X'}$ and if $t \in T_{X'}$
with length at most the length of some element in $d$, then $t \in d$.  It
follows that $T_{X'} \in [d,S]$.

For Part (2), suppose that $S \subseteq T$ and $[d,S] \neq \emptyset$.  We
consider, the set $X$ of all splitting nodes $s$ of $T$ such that if $s$ is
above some element of $d$, then $s \in S$.  Clearly, $X \in \Sk$.  So we apply
Proposition \ref{skew-iso}, with $X$ and $Y=X^*$ to find $X' \subseteq X$ with
$\type(X') = \type(X^*)$ such that $T_X$ and $T_{X'}$ agree on the first
$\depth_T(d)$ levels.  This implies that $T'= T_{X'} \in [\depth_T(d),T]$ and
the choice of $X$ implies that $[d,T'] \subseteq [d,S]$, as required.
\end{proof}

\begin{claim}[A.4] Let $d = d_n(S)$ for some $S$.  For all $\mathcal{O}
\subseteq \{ d_{n+1}(S') \mid S' \in \mathcal{T}\}$ and all $T \in \T$ with
$[d,T] \neq \emptyset$, there is $T' \in [\depth_T(d),T]$ such that
$d_{n+1}[d,T'] \subseteq \mathcal{O}$ or $d_{n+1}[d,T'] \subseteq
\mathcal{O}^c$. \label{A.4}  \end{claim}

This follows from a modification of the Halpern-L\"auchli theorem \cite{HL}.
We let $\WS$ be the set of $T \subseteq 2^{<\N}$ such that there is $L \subseteq
\mathbb{N}$ such that

\begin{enumerate}
\item for all $t \in T$, $\vert t \vert \in L$,
\item for all $t \in T$ and $l \in L$, $t \upharpoonright l \in T$,
\item $T$ is $\wedge$-closed,
\item for all $t \in T$ there are incompatible $t_0,t_1 \in T$ extending $T$ and
\item for all $l \in L$, there is at most one node $t \in T$ of length $l$ such
that $t \frown 0$ and $t\frown 1$ both have extensions in $T$.
\end{enumerate}

We call $L$ \emph{the level set} of $T$.

Note that for $T \in \mathcal{T}$ as in Theorem \ref{thm3} and $s \in T$, the
following is a member of $\WS$: the set of $t \in T$ such that $t$ extends $s$
and the length of $T$ is the same as a splitting node of $T$.  So elements of
$\WS$ appear as natural ``cones" inside elements of $\mathcal{T}$.

We prove a version of the Halpern-L\"auchli theorem for products of trees in
$\WS$ with an additional restriction, which will correspond to Claim \ref{A.4}.
In the following theorem, we interpret $\prod_{i<d}T_i$ as the level product,
that is, elements of the product are tuples coming from a common level of each
$T_i$.

\begin{theorem} \label{new HL}  Let $\prod_{i<d} T_i$ be a finite product of
trees $T_i \in \WS$ with a common level set and the property that for all $m \in
\mathbb{N}$ exactly one of $T_i(m)$ for $i<d$ contains a splitting node. For
every finite coloring $c$ of $\prod_{i<d}T_i$ and every $j<d$, there is a
sequence of trees $S_i \subseteq T_i$ with $S_i \in \WS$ having a common level
set such that $c$ is constant on $\{\bar{x}=(x_0, \dots x_{d-1}) \in \prod_{i<d}
S_i \mid \bar{x}$ is a level sequence and $x_j$ is a splitting node$\}$.
\end{theorem}

We note that obvious partition of $\prod_{i<d}T_i$ by the location of the
splitting node (if it exists) cannot be made monochromatic in the sense of the
theorem.  By applying the theorem for each $j<d$, we can reduce any coloring to
one that is constant on the pieces of this partition.  Here we ignore elements
of the product which do not contain a splitting node.

The proof makes use of the somewhere dense matrix version of the
Halpern-L\"auchli theorem, see Chapter 3 of \cite{TIRS}.

\begin{theorem}\label{sdhl}
For every finite sequence of trees $T_i$ for $i < d$ and every finite partition
of $\prod_{i<d} T_i$, one of the pieces of the partition must contain a
somewhere dense matrix.
\end{theorem}

We recall that a \emph{matrix} is a subset of the product $\prod_{i<d}T_i$ which
is of the form $\prod_{i<d}X_i$.  A matrix $\prod_{i<d}X_i$ is \emph{somewhere
dense} if there are $(x_0, \dots x_{d-1})$ and $k > \max_{i<d}(\level(x_i))$
such that each $X_i$ is $k$-$x_i$-dense.  A set $X \subseteq T$ is $k$-$x$-dense
if every extension of $x$ on level $k$ of $T$ has an extension in $X$.

\begin{proof}[Proof of Theorem 4]  The proof is a modification of the proof of the Theorem 3.2 of
\cite{TIRS}, the strong subtree version of the Halpern-L\"auchli theorem.
We assume without loss of generality that $j=0$.

\begin{claim}\label{updown} For every coloring $c$ of $\prod_{i<d}T_i$, there are a node
$(x_0, \dots x_{d-1}) \in \prod_{i<d}T_i$, $k \in \mathbb{N}$, sets $X_i$ for
$i<d$ and a color $r$ such that
\begin{enumerate}
\item $x_0, \dots x_{d-1}$ are on the same level,
\item $X_0$ is $k$-$x_0$-dense and
\item for all $u \in T_0(k)$ above $x_0$, there is a
splitting node $v$ above $u$ on some level $m$ such that for all $i >0$,
$X_i \cap T_i(m)$ is $k$-$x_i$-dense and $c$ is constant with value $r$ on
$\{v\} \times \prod_{0<i<d} X_i \cap T_j(m)$.
\end{enumerate} \end{claim}

\begin{proof} As in the proof of Theorem 3.2 of \cite{TIRS}, there is $n
\in \mathbb{N}$ such that every $\bar{c}: \prod_{i<d} T_i \restrict n \to l$
satisfies the conclusion of Theorem \ref{sdhl}.

Define $h_0:T_0 \restrict n \to T_0$ by letting $h_0(t)$ be the least splitting
node above $t$ of height at least $n$.  Next for $0<i<d$ and $t \in T_0
\restrict n$, define $h_{t,i}: T_i \restrict n \to T_i$ by $h_{t,i}(u)$ is any
point of $T_i$ on the same level as $h_0(t)$.
Now define $\bar{c}$ on $\prod_{i<d} T_i \restrict n$ by $\bar{c}(t_0, \dots
t_{d-1}) = c(h_0(t),h_{t_0,1}(t_1), \dots h_{t_0,d-1}(t_{d-1}))$.  By the finite
version of Theorem \ref{sdhl}, is a somewhere dense matrix
$\prod_{i<d}\bar{X}_i$ as witnessed by $(x_0, \dots x_{d-1})$ and $k \in
\mathbb{N}$.  By moving the nodes $x_i$ upwards in the tree we can assume that
$x_0, \dots x_{d-1}$ are on the same level.

We check that $X_0 = h_0[\bar{X_0}]$ and for $0<i<d$, $X_i = \bigcup_{t \in
\bar{X}_0} h_{t,i}[\bar{X}_i]$ satisfy the claim.  $X_0$ is $k$-$x_0$-dense,
since $\bar{X}_0$ is. Let $r$ be the constant value of $\bar{c}$.  Suppose that
$u \in T_0(k)$ above $x_0$.  Let $t \in \bar{X}_0$ above $u$ using the fact that
$\bar{X}_0$ is $k$-$x_0$-dense.  By thinning $\bar{X}_0$ we can assume that $t$
is unique.  By the definition of $\bar{c}$ and the $X_i$, $c$ is constant with
value $r$ on the set $\{h_0(t)\} \times \prod_{0<i<d} h_{t,i}[\bar{X}_i]$.  By
the uniqueness of $t$, $h_{t,i}[\bar{X}_i] = X_i \cap \level(h_0(t))$.  This
finishes the proof.  \end{proof}

The following claim can be used inductively to construct the subtrees $S_i$.  We
note the trees $S_i$ when $0 < i < d$ must be perfect and so the inductive
construction must include some splitting nodes for these $S_i$.  These splitting
nodes are irrelevant to the conclusion of the theorem.

\begin{claim}\label{ds} There is a level sequence $(x_0, \dots x_{d-1}) \in
\prod_{i<d} T_i$ such that for all $k\in \mathbb{N}$, there are sets $X_i$ for
$i<d$ and a color $r$ satisfying the conclusion of the previous claim relative
to $k$.  \end{claim}

The proof of the claim is essentially the same as the proof of Theorem 3.2 of
\cite{TIRS}, so we just give a brief outline.  Assuming the claim fails,
we have that for each level sequence $\bar{x}$ there is $k_{\bar{x}}$ witnessing
the failure.  We choose a sequence $k_n \in \mathbb{N}$ with the property that $k_{n+1}$ is
greater than $k_{\bar{x}}$ for every element $\bar{x} \in \prod_{i<d}T_i(m)$ for
$m \leq k_n$.  We can also ensure that if we set $T_i^* = \bigcup_{n \in
\mathbb{N}}T_i(k_n)$, then $T_i^* \in \WS$.  Applying the first claim
above to the restriction of $c$ to $\prod_{i<d}T^*_i$ gives a contradiction.
\end{proof}

We can now verify Claim \ref{A.4}.  Let $d=d_n(S)$ for some $S \in \T$.  Let
$\mathcal{O} \subseteq \{ d_{n+1}(S') \mid S' \in \T\}$ and let $T \in \T$ with
$[d,T]\neq \emptyset$.  Let $k = \depth_T(d)$.  Let $x_0, \dots x_{k}$
enumerate the immediate successors in $2^{<\mathbb{N}}$ of maximal elements of
$d_k(T)$.  We will define a coloring of $\prod_{i\leq k}T \upharpoonright x_i$
where $T \upharpoonright x_i$ is the set of $s\in T$ such that $x_i \sqset s$.
For $\bar{y} \in \prod_{i\leq k}T \upharpoonright x_i$, let $d_{\bar{y}}$ be
the set of $s \sqset y_i$ for some $i$ such that $y_i$ extends some elements of
$d$.  Note that there is $j \leq k$ such that every $d_{n+1}(S)$ containing $d$
has its top most splitting node (in $T$) above $x_j$.

Define a coloring $c(\bar{y})$ which takes value $0$ if $d_{\bar{y}} \notin \O$
and value $1$ otherwise.  Let $S_i \subseteq T_{x_i}$ be obtained by Theorem
\ref{new HL} applied to this coloring with the $j \leq k$ fixed above.

Applying Proposition \ref{skew-iso} as in the proof of Claim \ref{A.3} with $S
\in [\depth_T(d),T]$ and $S \upharpoonright x_i \subseteq S_i$ for all $i<d$.
It follows that for all $d' = d_{n+1}(S')$ for some $S' \subseteq S$ with $d
\sqset s'$, there is $\bar{y}$ such that $d' = d_{\bar{y}}$ hence $d_{\bar{y}}$
is either in $\O$ or not based on $c(\bar{y})$, which is constant.

\begin{remark} The partial order of containment on perfect trees is known to set
theorists as Sacks forcing.  Ramsey properties of Sacks forcing have been
studied in \cite{SW} and \cite{Lag}. \end{remark}

\section{The proof of Theorem \ref{thm2} and related theorems for other
structures}\label{sec:other}

In this section, we return to Theorem \ref{thm2} and indicate the differences in
the proof from Theorem \ref{thm3}.  By the discussion at the end of the previous
section, it is enough to prove the analogs of Claims \ref{A.1}, \ref{A.2},
\ref{A.3} and \ref{A.4} for
the space $(\R, \subseteq, d_n)$.  The analogs of Claims \ref{A.1}, \ref{A.2}
and \ref{A.3} are
straightforward.  The analog of Claim \ref{A.4} is another version of the
Halpern-L\"auchli theorem this time for products of pairs of the form $(T,P)$
where $T \in \WS$ and $P$ is a dense set of nonsplitting nodes which are
``close" to the splitting nodes of $T$ in the sense of Proposition \ref{setup}.

We form products of pairs of this form $\prod_{i<d} (T_i,P_i)$ when the $T_i$
have a common level set and for every level $l$, there is at most one of either
a splitting node of some $T_i$ or an element of some $P_i$ on level $l$.  Such a
product has a natural sequence of dense sets $D_i = \{ \bar{x} \in
\prod_{i<d}T_i \mid x_i \in P_i\}$.  We note that these dense sets come from a
product of dense subsets of the $T_i$, namely the product of $P_i$ together with
the product of $T_j \upharpoonright L$ for $j \neq i$ where $L$ is the set of
levels appearing in $P_i$.

We have the following version of the Halpern-L\"auchli theorem.

\begin{theorem}  Let $(T_i,P_i)$ for $i<d$ be as above.  Let $c$ be a finite
coloring of $\prod_{i<d} T_i$.  Then for all $j<d$ there are $S_i \subseteq T_i$
with a common level set and $Q_i \subseteq S_i$ dense so that the pairs
$(S_i,Q_i)$ are as above such that $c$ is constant on $D_j$ and $\{ \bar{x} \in
\prod_{i<d}S_i \mid x_j$ is a splitting node of $S_j\}$.
\end{theorem}

Similar to Theorem \ref{new HL}, there is a natural partition of
$\prod_{i<d}T_i$ into the sets $D_i$, the sets $\{ \bar{x} \in \prod_{i<d}S_i
\mid x_j$ is a splitting node of $S_j\}$, and the rest of the product.  By
iterating the theorem, we get that every coloring reduces to a coloring that
this constant on the pieces of this partition with the exception of ``the rest
of the product".

The proof of this theorem follows the outline of the proof of Theorem \ref{new
HL} using Theorem \ref{sdhl}.  It is enough to handle the cases of $D_j$ and $\{
\bar{x} \in \prod_{i<d}S_i \mid x_j$ is a splitting node of $S_j\}$ separately.
We indicate some of the parallels:

\begin{enumerate}

\item Claim \ref{updown} uses the fact that $\{ \bar{x} \in \prod_{i<d}S_i \mid
x_j$ is a splitting node of $S_j\}$ is a kind of ``dense subproduct", which is
exactly the property of $D_j$ we isolated at the beginning of the section.

\item Claim \ref{ds} and its proof remain essentially the same.  The inductive
construction of the infinite set should ensure that the restriction of the
product $\prod_{i<d}(T_i,P_i)$ is again of the same form.

\item The use of Claim \ref{ds} to construct the trees $S_i$ and dense sets
$Q_i$ is also similar.  Every required configuration of nodes is dense and where
we construct new elements of $D_j$ (or $\{ \bar{x} \in \prod_{i<d}S_i \mid
x_j$ is a splitting node of $S_j\}$ depending the coloring) we make use of the
matrices from Claim \ref{ds}.

\end{enumerate}

We end this section with some remarks about related theorems for more complex
structures.  Similar techniques can be used to prove Ramsey theorems for copies
of the Rado graph.  We indicate briefly how this is done.  Define a graph $E$ on
$2^{<\mathbb{N}}$ where we put an edge between $s$ and $t$ if $\vert s \vert <
\vert t \vert$ and $s(\vert t \vert) =1$.  It is straightforward to show that
any countable graph embeds in $(2^{<\mathbb{N}}, E)$.  So we consider spaces of
copies of Rado subgraphs of $(2^{<\mathbb{N}}, E)$.  

As with copies of the rationals, there are Rado subgraphs which are antichains
in the tree structure on $2^{<\mathbb{N}}$.  These subgraphs can be encoded as
pairs $(T,P)$ as above with an edge relation on $P$.  We note that the edge
relation in this context is no longer given by ``passing number".  Each element
of $P$ realizes some type over the elements of $P$ that are shorter.  The
arguments above can be carried out under the assumption that every type of
element we need to realize to construct a copy of the Rado graph is dense in the
underlying tree.  For examples of copies of the Rado graph, which fail this
condition see \cite{DZ} Section 8.3.  We note that these copies fail the
``closeness" condition used above.

Other structures satisfying similar density conditions have been considered by
Coulson, Dobrinen and Patel, \cite{CDP1,CDP2} and Dobrinen \cite{D-ISDAP}

This structure of proof given above fails for graphs with forbidden
substructures.  We give one such example.  A universal triangle free graph $F$
can be defined on $2^{<\mathbb{N}}$ by putting an edge between $s$ and $t$ if
$\vert s \vert < \vert t \vert$, $t(\vert s \vert) =1$ and there is no $k< \vert
s \vert$ such that $s(k)=t(k)=1$.  Consider the subtrees $T_0$ and $T_1$
consisting of nodes starting with $0$ and $1$ respectively.  Then the set of
pairs $(s,t) \in T_0 \times T_1$ which form an edge in $F$ is the complement of
a dense subset of $T_0\times T_1$.  This makes it clear that different
techniques are required.  This has been carried out in \cite{H,Stree} using the
Hales-Jewett theorem and in \cite{DZ} using the Erd\"os-Rado theorem.

\section{Ramsey spaces of downwards closed sets}\label{sec:dc}

Big Ramsey degrees of the rationals were computed by Devlin \cite{Devlin}
building on work of Laver.  In \cite{TIRS}, the first author gives
a presentation of Devlin's work and a measurable generalization in Theorem
6.13.  The work of this section is in the context of this measurable
generalization, so we describe it in some detail.  The work in this section also
generalizes Theorem 6.29 of \cite{TIRS}.

We fix some notation and make some definitions. Let $U$ be a $\sqset$-downwards
closed, finitely branching subset of $\N^{<\N}$.  Throughout the section we will
assume the following regularity properties of $U$:
\begin{enumerate}
\item For every level, the elements of that level have the same number of immediate successors,
which is nondecreasing as a function of the level.
\item For every $u \in U$, the set of $i$ such that $u \frown \langle i \rangle
\in U$ is an initial segment of $\mathbb{N}$.
\end{enumerate}

Let $\S_\infty(U)$ be the topological Ramsey space of all strong subtrees of
$U$, see \cite{TIRS} Chapter 6.  Briefly, $T \subseteq U$ is a strong subtree if
every level of $T$ is contained in a level of $U$ and for all $t \in T$ every
immediate successor of $t$ in $U$ has an extension on the next level of $T$.

For $X \subseteq U$, let $X^\wedge = \{ s \wedge t \mid s,t \in X\}$.

\begin{definition} For $A,B \subseteq U$, we say that $A,B$ have the same
embedding type if there is a bijection $f:A^\wedge \to B^\wedge$ such that 
\begin{enumerate}
\item $s \sqset t$ if and only if $f(s) \sqset f(t)$,
\item $\vert s \vert < \vert t \vert$ if and only if $\vert f(s) \vert < \vert
f(t) \vert$
\item $\vert s \in A$ if and only if $f(s) \in B$, and
\item $t(\vert s \vert) = f(t)(\vert f(s) \vert)$ when $\vert s \vert < \vert t
\vert$.
\end{enumerate}
\end{definition}

In symbols we write $A \Em B$.  Theorem 6.13 of \cite{TIRS} shows that suitably
measurable finite colorings of the collection $\mathcal{R}$ of infinite $A$ with
a common embedding type can be made constant on a set of the form $\{ B \mid B
\subseteq T\}$ where $T \subseteq U$ is a strong subtree.  We remark that
without some assumptions on $A$ and $U$, the set $\{ B \in\mathcal{R} \mid B
\subseteq T\}$ may be empty.

In this section, we give a natural ``downwards closed" condition on the
embedding type $A$ which ensures that the pair $\mathcal{R},\mathcal{S}_\infty$ forms a
``Ramsey space".  This improves Theorem 6.13 of \cite{TIRS} in two important
ways.  First, it allows us to consider colorings which fix a finite initial
segment of some $A \in \mathcal{R}$ and make them monochromatic.  Second, it
gives a characterization of the Ramsey subsets of $\mathcal{R}$ defined using $\S_\infty$
using an abstract notion of Baire measurability that comes from $\S_\infty$.

The key difference difference between the topological Ramsey space context used
above and the Ramsey space context of this section is that the objects we color
(sets with a common embedding type in $\mathcal{R}$) are
different from the sets we use to control the coloring (strong subtrees in
$\S_\infty(U)$).  In this more general setting, we can still define sets $[a,T]
\subseteq \mathcal{R}$ where $a$ is a finite approximation of a element of $\R$
and $T$ is a strong subtree of $U$.  The notions of Baire and
Ramsey can be defined in analogy with Baire measurability in the Ellentuck
topology and
Definition \ref{def:Ramsey}, but in this context the notion of Baire does not
come from a topology.  These will be defined precisely below.  The pair
$\R,S_\infty(U)$ forms a Ramsey space with suitable finite approximations if the
Ramsey and Baire sets coincide, Ramsey null and meager sets coincide and Ramsey
sets are closed under the Souslin operation.

In this section, we will assume familiarity with the axioms A.1 through A.4.
See \cite{TIRS} Section 4.2 for a description of the axioms and a proof that any
pair $\mathcal{R},\mathcal{S}$ satisfying the axioms with $\mathcal{S}$ closed
is a Ramsey space.

The following definitions are used throughout the section.

\begin{enumerate}
\item Let $A \subseteq U$ be infinite.  Define $\R(A) = \{ B \subseteq U \mid B
\Em A \}$.
\item Let $D(A)$ be the set of $s \restrict | t |$ where $s,t \in A$ and $| t |
\leq | s |$.
\item For $X \subseteq U$, let $\Vert X  \Vert = \{ \vert s \vert \mid s \in
X\}$.
\item For $X \subseteq U$ and $T \in \S_\infty(U)$, let $\C_X(T) = \{S \in
S_{\leq \infty}(T) \mid \Vert X^\wedge \Vert = \Vert S \Vert$ and $X
\subseteq S \}$.
\end{enumerate}

The axiomatization requires finite approximations for both $\mathcal{R}(A)$ and
$\mathcal{S}_\infty(U)$.  $\S_\infty(U)$ can be given a topological Ramsey space
structure, which is similar to the structure on trees in Theorem \ref{thm3}.
In particular, the $n^{th}$ finite approximation of $T$ is subtree consisting of
the first $n$ levels of $T$.

Next we define the finite approximations for the set $\R(A)$.

\begin{enumerate}
\item For $B \in \R(A)$ and $T \in S_\infty(U)$, write $A \leq^o T$ for $A
\subseteq U$.
\item Define $r_n(B)$ for $B \in \R(A)$ to be the intersection of $B$ with the
first $n$ levels of $U$ where it is nonempty.
\item Let $\AR_n= \{r_n(B) \mid B \in \R(A)\}$ and $\AR = \bigcup_{n \in \N}\AR_n$.
\item For $a \in \AR$ and $t \in S_{<\infty}(U)$ define $a \leq^o_{fin} t$ if
$a \subseteq t$ and $\max(\Vert a \Vert) = \max(\Vert t \Vert)$.
\end{enumerate}

This allows us to define the notion of Baire.

\begin{definition} We say that $\X \subseteq \R(A)$ is $\S_\infty$-Baire if for
any $a \in \AR$ and any $T \in \S_\infty(U)$, there are $b \in \AR$ and $T'
\subseteq T$ such that $a \sqset b$, $[b,T'] \neq \emptyset$ and $[b,T']
\subseteq \X$ or $[b,T'] \cap \X = \emptyset$. \end{definition}

The first main theorem of the section is the following:

\begin{theorem} \label{thm:dc1} For any infinite $A \subseteq U$,
$\R(D(A)),\S_\infty (U)$ with the approximations $r_n$ is a Ramsey space.
\end{theorem}

When the set $A \neq D(A)$, there are natural clopen sets which are not Ramsey.
We give one such example.  Consider the set $X$ of pairs $(s,t) \in (2^{<\N})^2$
such that $s,t$ are incomparible, $\vert s \vert < \vert t \vert$, $t(\vert s
\vert) = 0$ and $s <^* t$ (as defined in Section \ref{sec:main1}).  Let $u$ be a
finite strong tree of height at least three and $s_0 \in u$ with $\vert s_0
\vert = \max(\Vert u \Vert)$ be least under $<^*$.  We define a coloring $c$ of
$\{t \in U \mid (s_0,t) \in X\}$ by $c(t) = t \upharpoonright \vert s_0 \vert$.
This coloring cannot be made constant on any strong subtree of $U$ with $u$ as
an initial segment.  It is straightforward to use this failure of a Ramsey
property to construct $A$ and clopen subsets of $\R(A)$ which are not Ramsey
under the approximations $r_n$.  It is clear that having $A=D(A)$ avoids this
coloring.

For an arbitrary $A$, we show that colorings like the one above are essentially
the only bad colorings.  We do this by showing that Baire measurable sets are
exactly those satisfying a weak Ramsey property defined using the approximations
$r_n$.

\begin{definition} We say that $\X \subseteq \R(A)$ is $\S_\infty$-Ramsey if for
every basic set $[a,T]$ there is $T' \in [\depth_T(a),T]$ such that for all $d$
for which there is $B \in \R(A)$ with $D(B) \restrict \max \Vert a \Vert = d$,
the set $\{B \in [a,T'] \mid D(B) \restrict \max \Vert a \Vert = d \}$ is either
contained in or disjoint from $\X$.  We say that $\X \subseteq \R(A)$ is
$\S_\infty$-Ramsey null if for all $[a,T]$ there is $T' \in [\depth_T(a),T]$
such that $[a,T']$ is disjoint from $\X$. \end{definition}

For a basic set $[a,T]$, we define $B_a^T = \{ D(B) \restrict \max \Vert
a \Vert \mid
B \in [a,T]\}$.  Note that $B_a^T$ is finite.  We note that when $A=D(A)$, then
$B_a^T$ is a singleton and hence in this case it is the usual notion of
$\S_\infty$-Ramsey.

We note the following easy proposition.

\begin{proposition}\label{prop:backwards} If $\X \subseteq \R(A)$ is
$\S_\infty$-Ramsey, then it is $S_\infty$-Baire.  Moreover if $\X$ is
$S_\infty$-Ramsey null, then it is $\S_\infty$-meager. \end{proposition}

The second main theorem of the section is the following:

\begin{theorem}\label{thm:weak ramsey} If $\X \subseteq \R(A)$ is
$\S_\infty$-Baire, then it is $\S_\infty$-Ramsey and if $\X \subseteq \R(A)$ is
$\S_\infty$-meager, then it is $\S_\infty$-Ramsey null. \end{theorem}

The second main theorem will be proved using the first by considering the
bijection $B \mapsto D(B)$ between $\R(A)$ and $\R(D(A))$.

\begin{proof}[Proof of Theorem \ref{thm:dc1}] Axioms A.1 and A.2 are immediate.

Before moving on to A.3, we need to following.

\begin{proposition} \label{basic1} If $A \Em B$, then $D(A) \Em D(B)$
\end{proposition}

This is immediate from the definition of embedding type.

\begin{proposition} \label{basic2} If $A = D(A)$ and $B \Em A$, then $D(B)=B$.
\end{proposition}

This is immediate from the fact that $\Em$ preserves length and $\sqset$.

Recall the basic property of $\C$, see \cite{TIRS} Lemma 6.12.

\begin{lemma}\label{envelope} If $A \Em B$ and $\C_A(T) \cap \C_B(T) \neq
\emptyset$, then $A=B$. \end{lemma}

From this we have the following:

\begin{proposition}  For every $T \in \S_\infty$ and $A \subseteq U$, there is a
unique $B$ such that $B \Em A$ and $T \in \C_B(U)$. \end{proposition}

\begin{proof} By Lemma \ref{envelope}, $B$ is unique if it exists.  Recall our
regularity assumptions on $U$ from the beginning of the section.

Let $s_n$ enumerate the nodes of $A^\wedge$ such that $n<m$ implies $\vert s_n
\vert \leq \vert s_m \vert$. We construct nodes $t_n$ for $n \in \N$ such that
$s_n \mapsto t_n$ is a bijection from $A^\wedge$ to $B^\wedge$ which witnesses
$A \Em B$.

Let $t_0$ be the minimum of $T$ and suppose that we have constructed $t_i$ for
all $i <n$.  Let $s_i$ be the longest node in $A$ such that $s_i \sqset s_n$.
Let $t_{i_0}, \dots t_{i_k}$ where $i_j < n$ be elements of $B$ representing all
lengths of elements of $B$ between $\vert t_i \vert$ and $\vert t_{n-1} \vert$.

If $\vert t_n \vert = \vert t_{n-1} \vert$, then set $m = \vert t_n \vert$.
Otherwise let $m$ be the minimum length of an element of $T$ above $\vert
t_{n-1} \vert$.

By induction, using the fact that $T$ is a strong tree and our regularity
assumption on $U$, we can construct $t_n$ of length $m$ such that $t_i \sqset
t_n$ and for all $j\leq k$, $t_n(\vert t_{i_j} \vert) = s_n(\vert s_{i_j}
\vert)$.

This completes the construction.  A straightforward proof by induction shows
that $\{s_n \mid n \in \N\} \Em \{t_n \mid n \in \N\}$.  Moreover if we set $B =
\{ t_n \mid s_n \in A\}$, then $B^\wedge = \{t_n \mid n \in \N\}$. \end{proof}

We call $B$ the \emph{natural copy} of $A$ inside $T$.

\begin{claim} Axiom A.3 (1) and (2) hold for $\R(A),\S_\infty(U)$ when $D(A) =
A$. \end{claim}

\begin{proof}  We start with part (1).  Let $a \in \AR(A)$ and $T \in
\S_\infty(U)$ with $n=\depth_T(a)< \infty$.  Suppose that $S \in [n,T]$.  Note
that $[n,T]$ is a set of strong subtrees.   Let $s \in \C_a(S)$ and $S' \leq S$
be such that $s \sqset S'$.  Then let $B$ be the natural copy of $A$ inside
$S'$.  It follows that $B \in [a,S]$.

Next we prove part (2).  Let $a \in \AR(A)$ and $S,T \in \S_\infty(U)$ with $S
\leq T$ and $[a,S] \neq \emptyset$.  Let $n= \depth_T(a)$.  Choose $T'$ to be a
strong tree in $[n,T]$ such that for all $x \in a(max)$, $T'_x = S_x$.  Note
that for $x \in T(n) \setminus a$ we can take $T'_x$ to be any strong
subtree of $T_x$ with the same levels as $S$ above level $n$.

Now we claim that $[a,T'] = [a,S]$.  Suppose that $r_{\vert a\vert}(B) = a$.
Then since $D(B)=B$ by Proposition \ref{basic2}, we have that every element
of $B \setminus a$ is above some element $x \in a(max)$ where we arranged that
$T'_x=S_x$.  This finishes the proof. \end{proof}

\begin{claim} If $D(A) = A$, then Axiom A.4 holds for $\R(A),\S_\infty(U)$.
\end{claim}

\begin{proof}  Suppose that $a \in \AR$ has length $l$, $\O \subseteq
\AR_{l+1}$ and $T \in \S_\infty$ with $[a,T] \neq \emptyset$.  We work to
find a strong subtree $S \in [\depth_T(a),T]$ such that $r_{l+1}[a,S]$ is either
contained in or disjoint from $\O$.

Let $t \in \C_a(T)$.  Note that since $D(A) = A$, for every $B \in [a,T]$, every
element of $B$ above level $l$ is $\sqset$ above some maximal element of $a$.

Let $\O^* = \bigcup_{b \in \O} \C_b(T)$.  Then
apply the pigeonhole principle in $\S_\infty$ to the set $\O^*$ and the basic
open set $[t,T]$ to find a $T' \in [t,T]$ such that $s_{l+1}[t,T']$ is either
contained in or disjoint from $\O^*$.  Let $S \in [\depth_T(a), T]$ be such that
for all maximal elements of $t$, $S \upharpoonright x =T' \upharpoonright x$.

Suppose that $s_{l+1}[t,T'] \subseteq \O^*$ and $b \in r_{l+1}[a,S]$.  Note that
$\C_b(T') \neq \emptyset$ since every maximal element of $b$ is above a maximal
element of $a$ and $S$ and $T'$ agree above maximal elements of $a$.  So let $s
\in \C_b(T')$.  By assumption $s \in \O^*$, hence there is $b' \in \O$ such that
$s \in \C_{b'}(T)$.  By Lemma \ref{envelope}, we have that $b=b'$ and hence $b
\in \O$ as required.

For the other half of the dichotomy, we assume that there is $b \in r_{l+1}[a,S]
\cap \O$.  Then $\C_b(S)$ is nonempty and any $s \in \C_b(S)$ is in
$s_{l+1}[t,T'] \cap \O^*$, which finishes the proof. \end{proof}

This finishes the proof of Theorem \ref{thm:dc1}. \end{proof}

We are now ready to give the proof of Theorem \ref{thm:weak ramsey}

\begin{proposition} The map $A \mapsto D(A)$ is a bijection between $\R(A)$ and
$\R(D(A))$. \end{proposition}

\begin{proof}  Suppose that $D=D(B)=D(B')$ where $B \Em B'$.  Let $T$ be a
strong tree in $\C_D(U)$.  Then since $B,B'$ and $D$ have the same set of
levels, $T$ is in both $\C_B(U)$ and $\C_{B'}(U)$.  By Lemma \ref{envelope},
$B=B'$.  So the map is injection.

Suppose that $D \Em D(A)$.  Let $T \in \C_D(U)$.  Let $B \subseteq T$ be the
natural copy of $A$ in $T$.  Then by Proposition \ref{basic1}, $D(B) \Em D$.
Moreover, $T \in \C_D(U) \cap \C_{D(B)}(U)$, hence by Lemma \ref{envelope},
$D(B) = D$.  So the map is surjective. \end{proof}

\begin{proposition}\label{forward} For every basic set $[a,T]$ in
$\R(A),\S_\infty$, the set $D([a,T])$ is a finite union of basic sets in
$\R(D(A)),\S_\infty$.  \end{proposition}

\begin{proof}  Let $l$ be the length of $a$, then the set $Z = \{ D(B) \restrict
l \mid B \in [a,T]\}$ is finite and we claim $D([a,T]) = \bigcup_{d \in Z}
[d,T]$.  The reverse inclusion is not completely obvious.  Suppose that $B' \Em
A$ is such that $D(B') \in [d,T]$ for some $d \in Z$.  Then $B' \restrict l \Em
a$ and is contained in $d$.  Hence any $s \in \C_d(T)$ is in both
$\C_a(T)$ and $\C_{B' \restrict l}(T)$.  So by Lemma \ref{envelope}, $a= B'
\restrict l$.  It follows that $D(B') \in D([a,T])$. \end{proof}

\begin{proposition} \label{backward} For every basic set $[d,T]$ in
$\R(D(A)),\S_\infty$, the set $\{A \in \R \mid D(A) \in [d,T] \}$ is a countable
union of basic sets in $\R(A),\S_\infty$ \end{proposition}

\begin{proof}  Let $l$ be the height of $d$.  Let $Z$ be the set of $a \in \AR$
such that $a \subseteq T$ and $D(a) \restrict l = d$.  Then $\{B \in \R(A) \mid
D(B) \in [d,T] \} = \bigcup_{a \in Z} [a,T]$.  \end{proof}

The same proof shows that the map $B \mapsto D(B)$ is continuous with respect to
the metric topologies on $\R(A)$ and $\R(D(A))$.

\begin{proof}[Proof of Theorem \ref{thm:weak ramsey}]  We checked above that $\R(D(A)), \S_\infty$ is a Ramsey space
using the axioms.  We transfer its properties using the map $D$.  Using
the previous propositions, it is straightforward to show that $\X \subseteq
\R(A)$ is $\S_\infty$-Baire in $\R(A)$ if and only if $D(\X)$ is
$\S_\infty$-Baire in $\R(D(A))$.  A similar statement is true for
$\S_\infty$-meager.

Now suppose that $\X \subseteq \R(A)$ is $\S_\infty$-Baire and let $[a,T]$ be a
basic subset of $\R(A)$ and set $l = \max \Vert a \Vert$.  Let $d = D(B)
\restrict l$ for some $B \in [a,T]$ and let $T' \in \C_B(T)$.  We claim that
there is $T^*$ in $[l,T']$ such that $[d,T^*]$ is either contained in or
disjoint from $\X$.  This will finish the proof since there are only finitely
many such $d$ and each $T^*$ as above can be amalgamated with $T$.

Recall that $\R(D(A)),\S_\infty$ is a Ramsey space, so we apply the fact that
$D(\X) \subseteq \R(D(A))$ is $\S_\infty$-Ramsey.  (Note that using the
downwards closure, the seemingly weaker notion of $\S_\infty$-Ramsey defined
above coincides with the usual one for the space $\R(D(A)),\S_\infty$.)  Hence
there is $T^* \in [l,T']$ such that $[d,T^*]$ is either contained in or disjoint
from $D(\X)$.  As mentioned above this finishes the first statement of the
theorem.

If in addition we assumed that $\X$ was $\S_\infty$-meager, then $D(\X)$ is
$\S_\infty$-meager.  In this case, we can find $T^*\in [l,T]$ such that for all
$d \in B^T_a$, $[d,T^*] \cap D(\X) = \emptyset$.  It is immediate that $[a,T^*]
\cap \X = \emptyset$. \end{proof}

\begin{corollary}\label{metrically open}  Metrically open subsets of $\R(A)$ are
$\S_\infty$-Ramsey.  \end{corollary}

\begin{proof} $\R(A),\S_\infty$ satisfies $A.1$ and $A.2$.  So by Lemma 4.24 of
\cite{TIRS}, every metrically open subset $\O$ of $\R(A)$ is
$\S_\infty$-Baire.  Hence $\O$ is $\S_\infty$-Ramsey by the previous theorem.
\end{proof}

As a corollary of Theorem \ref{thm:weak ramsey} and Proposition
\ref{prop:backwards}, we can now check that the collections of
$\S_\infty$-Ramsey and $\S_\infty$-Ramsey null sets are well-behaved.

\begin{corollary} The $\S_\infty$-Ramey null sets form a $\sigma$-ideal.
\end{corollary}

\begin{proof}  Let $\X_n \subseteq \R(A)$ for $n \in \N$ be $S_\infty$-Ramsey
null.  By Proposition \ref{prop:backwards}, $\X_n$ is $\S_\infty$-meager.  In
the proof of Theorem \ref{thm:weak ramsey}, we showed that $D(\X_n)$ is
$S_\infty$-meager.  Since $\R(D(A)),\S_\infty$ is a Ramsey space, we have that
$D(\bigcup_{n \in \N}\X_n)= \bigcup_{n \in \N}D(\X_n)$ is $\S_\infty$-meager.
Again using Theorem \ref{thm:weak ramsey}, we have that $\bigcup_{n \in \N}\X_n$
is $\S_\infty$-meager and hence $\S_\infty$-Ramsey null as required.
\end{proof}

\begin{corollary}  The $\S_\infty$-Ramsey sets form a $\sigma$-algebra.
\end{corollary}

The proof is similar to the previous corollary.

\begin{corollary} The $\S_\infty$-Ramsey sets are closed under the Souslin
operation. \end{corollary}

The proof is straightforward using Theorem \ref{thm:weak ramsey}, Proposition
\ref{prop:backwards}, the fact that $D$ commutes with the Souslin operation and
preserves $S_\infty$-Baire sets in both directions.

We end the paper by noting that in the context of Theorem \ref{thm3}, we can
define the $n^{th}$ finite approximation of some $T$ to be the first $n$
splitting nodes of $T$ and the resulting notion of Ramsey coincides with Baire
measurability in the Ellentuck topology.  In this context, the notion of Baire
measurability in the Ellentuck topology is independent of the choice of finite
approximations.  Similar arguments should extend to our space of copies of
$\mathbb{Q}$ using Theorem \ref{thm2}.

\bibliography{refs}
\bibliographystyle{amsplain}

\end{document}